\documentclass[12pt]{amsart}

\usepackage{upref,amssymb,bm,mathrsfs}
\usepackage{enumerate}
\usepackage{mathtools}
\usepackage{soul}
\usepackage{float}

\usepackage[centering,width=6in,truedimen]{geometry}
\usepackage[colorlinks,pagebackref,pdfstartview=FitH]{hyperref}

\hypersetup{
    colorlinks,
    citecolor=blue,
    filecolor=black,
    linkcolor=blue,
    urlcolor=black
}

\theoremstyle{plain}
\newtheorem{thm}{Theorem}[section]

\newtheorem{lem}[thm]{Lemma}
\newtheorem{cor}[thm]{Corollary}
\newtheorem{conj}[thm]{Conjecture}

\newtheorem*{ques*}{Question}
\newtheorem{oques}[thm]{Open Question}
\newtheorem{oprob}[thm]{Open Problem}
\theoremstyle{definition}

\theoremstyle{remark}

\DeclareMathOperator{\hdim}{dim_H}

\DeclareMathOperator{\ubdim}{\overline{dim}_B}
\DeclareMathOperator{\lbdim}{\underline{dim}_B}

\newcommand{\N}{\mathbb N}

\newcommand{\R}{\mathbb R}

\numberwithin{equation}{section}
\renewcommand{\epsilon}{\varepsilon}

\newcommand{\bx}{\mathbf{x}}

\title[Self-affine sets with distinct lower and upper box dimensions]{Self-affine sets with distinct lower and upper box dimensions}

\author{Amlan Banaji}

\address{
Department of Mathematics and Statistics \\
University of Jyv\"askyl\"a \\
Agora, Mattilanniemi 2 \\
Jyv\"askyl\"a, 40100 \\
Finland
}
\email{banajimath@gmail.com}



\begin{document}

\begin{abstract}
	We construct an iterated function system, consisting of finitely many affine contractions on $\R^3$ with a common invertible diagonal linear part, whose attractor has distinct lower and upper box dimensions. This provides a counterexample to the folklore conjecture that the box dimension of every self-affine set exists. 
\end{abstract}

\maketitle

\section{Introduction}

\subsection{Background}
An iterated function system (IFS) on $\R^d$ is a finite collection $\Phi=\{\phi_i\}_{i=1}^\ell$ of contraction mappings from $\R^d$ to itself. Hutchinson's theorem~\cite{Hutch81} says that given an IFS $\Phi=\{\phi_i\}_{i=1}^\ell$ on $\R^d$, there exists a unique non-empty compact set $F\subset \R^d$, called the attractor of $\Phi$, such that
\[
F  = \bigcup_{i=1}^{\ell} \phi_i(F).
\]
Throughout this paper, we define a self-similar set to be the attractor of an IFS of invertible similarities, and a self-affine set to be the attractor of an IFS of invertible affine maps. 
The IFS and attractor are said to satisfy the strong separation condition if $\phi_i(F) \cap \phi_j(F) = \varnothing$ for all $i \neq j$. 

One of the fundamental problems in fractal geometry is to study the dimension theory of self-affine sets; see for instance~\cite{BSS2023, BisPe17,Falconer2014}. 
Three of the most commonly studied notions of fractal dimension are the lower and upper box (or Minkowski) dimensions, and the Hausdorff dimension. 
Given a non-empty bounded set $E \subset \R^d$, the lower box dimension and upper box dimension of $E$ are defined respectively by 
\[
\lbdim{E} = \liminf_{r\searrow 0} \frac{\log N_{r}(E)}{-\log r}, \qquad \ubdim{E} = \limsup_{r\searrow 0} \frac{\log N_{r}(E)}{-\log r},
\]
where $N_{r}(E)$ is the smallest number of open balls of radius $r$ needed to cover $E$. 
Hausdorff dimension involves covering the set in question with sets of potentially different sizes, and can be defined succinctly by  
\begin{equation*}
\hdim{E} = \inf \{ s > 0 : \forall \epsilon >0 \, \exists \mbox{ a cover } \{U_1,U_2,\dotsc\} \mbox{ of } E \mbox{ s.t. } \sum_i (\mbox{diam}(U_i))^s \leq \epsilon \}.
\end{equation*}
In general, $\hdim{E} \leq \lbdim{E} \leq \ubdim{E}$, and both inequalities can be strict. 
We say the box dimension of $E$ exists if its lower and upper box dimensions coincide. 
This paper concerns the following longstanding conjecture in the fractal geometry folklore, which was posed explicitly as~\cite[Question~1.3]{Jurga23} and \cite[Question~1.5]{BKK26}, and mentioned in~\cite[page~1548]{MorrisShmerkin}, \cite[page~680]{KolossvaryTypes}, \cite[page~3]{BanRu24}, and \cite[page~2]{BBFLX}. 
Both~\cite{Jurga23} and~\cite{BKK26} noted that the answer was ``widely conjectured to be affirmative,'' the latter as recently as July~2026. 
\begin{conj}
\label{conj:folklore}
The box dimension of every self-affine set exists. 
\end{conj}
There have been many partial results towards an affirmative answer to Conjecture~\ref{conj:folklore}. 
Falconer~\cite{Falconer1989} showed that the box dimension of every self-similar set exists and coincides with its Hausdorff dimension. 
In a landmark paper, Falconer~\cite{FalconerTypicalAffine} proved that under certain conditions, for Lebesgue almost every choice of translation vectors the box dimension of the resulting self-affine set in $\R^d$ exists and coincides with its Hausdorff dimension and with the natural `affinity dimension' upper bound. 
Bedford~\cite{Bedford} and McMullen~\cite{McMullen} independently constructed a class of planar self-affine sets which generally have distinct Hausdorff and box dimensions, but the box dimension of every Bedford--McMullen carpet exists. 
Existence of the box dimension has subsequently been established for many other special classes of self-affine sets in the plane~\cite{Baranski,BHR,FalconerAffineSecond,FalconerKempton,FengWang,FraserBoxLike,HR,HueterLalley,KaenmakiShmerkin,LG} and in higher dimensions~\cite{BKK26,Kirat,PanAffine,RapaportAffine}.

Recently, there have also been a few results showing non-existence of box dimension for classes of sets which are more general than self-affine sets. Non-existence of box dimension is possible for general IFS attractors~\cite{BBFLX}, for sub-self-affine sets~\cite{Jurga23}, and for infinitely generated self-similar sets~\cite{BanRu24}. 

\subsection{Results}
Our main result is an explicit counterexample showing that Conjecture~\ref{conj:folklore} is, surprisingly, false. 
The IFS is one of a family of IFSs depending on a parameter $s \in [0,1]$. 
Write $D_M \coloneqq \{0,1,\ldots,M-1\}$ for the digit set in a positive integer base $M$. 
The IFS $\Phi^{(s)}$ is defined to consist of the following affine contractions of $\R^3$ which map $[0,2] \times [0,1]^2$ into itself: 
\begin{equation*}
\begin{aligned}
 F^{(s)}_{a,b,c}(x,y,z) &\coloneqq \left(\frac{x+a+sb}{2^5},\frac{y}{2^5},\frac{z+c}{2^{10}}\right), \qquad a,b\in D_{2^5}, c\in D_{2^{10}}, \\
 G_d(x,y,z) &\coloneqq \left(\frac{x}{2^5},\frac{y+d}{2^5},\frac{z}{2^{10}}\right), \qquad d \in D_{2^5} \setminus \{0\}.
\end{aligned}
\end{equation*}
We use $G_0$ as another name for $F_{0,0,0}^{(s)}$. 
Fix a common labelling of these maps, so $\Phi^{(s)} = \{\phi_i^{(s)}\}_{i \in D_{2^{20} + 2^5 - 1}}$, noting that for $s \notin \mathbb{Q}$ these maps are all distinct. 
The attractor of $\Phi^{(s)}$ will be denoted by $F^{(s)}$. 
Note that the maps all have the same invertible linear part $\operatorname{diag}(2^{-5},2^{-5},2^{-10})$. 
\begin{samepage}
\begin{thm}\label{t:main}
    Let $t$ be the explicit Liouville number 
    \[ t \coloneqq \sum_{j=1}^{\infty} \frac{1}{2^{5 (j!)}}. \]
    Then the corresponding self-affine set $F^{(t)} \subset [0,2] \times [0,1]^2 \subset \R^3$ has distinct Hausdorff, lower box and upper box dimensions. 
\end{thm}
\end{samepage}

By a standard trick of lifting the IFS to a strongly separated IFS in higher dimensions, we have the following corollary. 
\begin{cor}\label{cor:higher}
    For all $d \geq 4$, there exists a self-affine set in $\R^d$ satisfying the strong separation condition which has distinct Hausdorff, lower box and upper box dimensions. All the IFS maps have a common invertible diagonal linear part. 
\end{cor}
As in Jurga's planar examples~\cite{Jurga23}, Corollary~\ref{cor:higher} gives an explicit example of a compact set $F \subset \R^4$ with non-existent box dimension which is invariant under a smooth map $f \colon \R^4 \to \R^4$, where $f$ is nonconformal and uniformly expanding on a neighbourhood of $F$ and restricts to $\tilde{\phi}_i^{-1}$ on each $\tilde{\phi}_i(F)$, where $\tilde{\phi}_i$ are the affine IFS contractions on $\mathbb{R}^4$.

\subsection{Idea behind the construction}

First note that $t_n \coloneqq \sum_{j=1}^{n} 2^{-5 (j!)}$ is an extremely good rational approximation to $t$ with denominator $2^{5 (n!)}$. 
At scales $r \gg 2^{-5\cdot (n+1)!}$, $F^{(t)}$ is indistinguishable from $F^{(t_n)}$. 

When $r = 2^{-10 (n!)} \gg 2^{-5\cdot (n+1)!}$, the level-$n!$ cylinders of $F^{(t_n)}$ lie in slabs with sidelengths comparable to $\sqrt{r}$, $\sqrt{r}$, $r$ respectively. 
Consider the subset of these cylinders which touch the $xz$-plane (arising from a string of $n!$ maps of type $F$), as this subset will already have large covering number at scale $r$. 
There are very many such cylinders whose $x$-translations are $r$-separated. 
Crucially, the $G$-type maps ensure that the $O(r)$-neighbourhood of each of these cylinders contains the entire leftmost $(r \times \sqrt{r} \times r)$-tube within the slab, which guarantees the large covering number at scale $r$, and hence the lower bound for upper box dimension. 
This also explains why three dimensions are crucial for the construction. 

For the upper bound for lower box dimension, note that at scales with $2^{-5\cdot (n+1)!} \ll r \ll 2^{-10 (n!)}$, the $x$-translations of the $(\sqrt{r} \times \sqrt{r} \times r)$-slabs containing the cylinders of $F^{(t_n)}$ either coincide or have separation $\gg r$. 
The relatively small number of $(\sqrt{r} \times \sqrt{r} \times r)$-slabs with $r$-separated $x$-translations, together with a combinatorial argument showing that the attractor within each slab is fairly sparse (see Lemma~\ref{l:upperboundcover}), can be used to give an upper bound on the covering number at scale $r$, and hence on the lower box dimension. 

Finally, projecting $F^{(t)}$ onto the $xy$- and $yz$-planes can be used to bound (and hence separate) the lower box and Hausdorff dimensions respectively. 
The projection to the $xy$-plane is a self-similar set whose box dimension exists and is at least $3/2$, and the images of a large $2^{-5n}$-separated subset of this projection under compositions of $n$ maps of the form $F_{a,0,c}$ (noting that these maps are independent of $t$) contain a large $2^{-10n}$-separated subset of $F^{(t)}$, resulting in a lower bound on the lower box dimension. 
On the other hand, the projection to the $yz$-plane is a Bedford--McMullen carpet whose Hausdorff dimension is known explicitly, and the Hausdorff dimension of $F^{(t)}$ is at most one more than the Hausdorff dimension of this carpet.

\subsection{Further questions}
The construction from Theorem~\ref{t:main} does not seem to easily give an example in the plane. 
\begin{oques}\label{q:plane}
    Does the box dimension of every self-affine set in $\R^2$ exist? 
\end{oques}
In fact, it is also known that there can be a gap between the Hausdorff and dynamical dimensions for self-affine IFSs in $\R^3$~\cite{DasSimmons}, but it is still open whether this is possible in the plane. 

Noting that our example in $\R^3$ is overlapping, one can ask about self-affine sets in $\R^3$ or $\R^2$ satisfying separation conditions. For instance one could ask the following.  
\begin{oques}\label{q:ssc}
    Does the box dimension of every self-affine set in $\R^3$ satisfying the strong separation condition exist?  
\end{oques}
By the lifting trick used in the proof of Corollary~\ref{cor:higher}, a negative answer to Open Question~\ref{q:plane} would imply a negative answer to Open Question~\ref{q:ssc}. 

It would also make sense to study the following problem. 
\begin{oprob}
    For a fixed $d \geq 2$, characterise all triples $(\hdim{F},\lbdim{F},\ubdim{F})$ which can be attained by a self-affine set $F \subset \R^d$. 
\end{oprob}
Of course, requiring a separation condition would give variants of this problem. 

Finally, throughout this paper we have worked only with self-affine IFSs consisting of invertible contractions, because this has become the standard assumption in the modern literature on self-affine sets. 
It would be natural to study the question of existence of box dimension for attractors of IFSs consisting of affine contractions (on $\mathbb{R}^2$, say) which are allowed to be non-invertible.

\section*{Acknowledgements}

\textbf{Funding:} 
The author was supported by the Marie Skłodowska-Curie Actions postdoctoral fellowship FoDeNoF (no. 101210409) from the European Union. 

\textbf{AI statement:} 
Some prompting resulted in ChatGPT~6.2 Astra (on max effort, with the Plus plan) coming up with an IFS of affine maps on $\mathbb{R}^3$ with common linear part $\operatorname{diag}(2^{-8},2^{-8},2^{-16})$ for which the box dimension of the attractor does not exist. Understanding why this construction works, the author then wrote the paper by hand using the IFS in the statement of Theorem~\ref{t:main} with common linear part $\operatorname{diag}(2^{-5},2^{-5},2^{-10})$, whose attractor has non-existent box dimension for reasons similar to those in the example provided by ChatGPT. 
The author attempted to make the construction, the proofs, and the ideas behind them as simple and transparent as possible. 
ChatGPT~6.2 was then used again to proofread the paper. 
The author takes full responsibility for the correctness of the results and proofs.

\section{Proofs of dimension bounds}

\subsection{Preliminaries}

Logarithms will be base-$2$ throughout the paper for convenience. 
We write $f \lesssim g$ to mean $f \leq C g$ for some absolute constant $C>0$, and $f \approx g$ if $f \lesssim g$ and $g \lesssim f$. Covering numbers $N_r$ using balls of radius $r$ or cubes of sidelength $r$, and maximum cardinalities of $r$-separated subsets, are comparable up to uniform multiplicative constants, so we can move freely between them in the proofs. 

First note that $(0,0,0)$ is the fixed point of $F^{(s)}_{0,0,0}$ so is contained in the attractor $F^{(s)}$ for all $s \in [0,1]$. 
Given $(i_1,i_2,\dotsc) \in D_{2^{20} + 2^5 - 1}^{\N}$ and $s \in [0,1]$, define 
\[ \pi^{(s)}(i_1,i_2,\dotsc) \coloneqq \lim_{k \to \infty} \phi_{i_1}^{(s)} \circ \dotsb \circ \phi_{i_k}^{(s)}(0,0,0). \]
The attractor of $\Phi^{(s)}$ can then be expressed as 
\[ F^{(s)} = \bigcup_{(i_1,i_2,\dotsc) \in D_{2^{20} + 2^5 - 1}^{\N}} \{\pi^{(s)}(i_1,i_2,\dotsc)\} . \]
The image under $\pi^{(s)}$ of all strings beginning with some fixed string $i_1,\dotsc,i_k$ is called the (level-$k$) cylinder set associated to $i_1,\dotsc,i_k$, and is contained in a closed slab of order $(2^{-5k} \times 2^{-5k} \times 2^{-10k})$. 
Given $k \in \N$, the attractor is contained in a union of cubes of size $2^{-10k + 1}$. Each such cube is indexed by a string $(i_1,\dotsc,i_k,\hat{i}_{k+1},\dotsc,\hat{i}_{2k})$, where $\hat{i}$ denotes an equivalence class of maps in the IFS where two maps are equivalent if they act in the same way in the first two coordinates. The first $k$ maps confine the $z$-coordinate to an interval of size $2^{-10k}$, while the $2k$ maps acting on the plane confine the $x$ and $y$ coordinates to intervals of length $\leq 2^{-10k+1}$ and $2^{-10k}$. 

We observe that varying the parameter $s$ by a small amount does not change the location of a point in the attractor with a given coding too much. 
\begin{lem}\label{l:varys}
    For all $s,u \in [0,1]$ and $(i_1,i_2,\dotsc) \in D_{2^{20} + 2^5 - 1}^{\N}$, 
    \[ |\pi^{(s)}(i_1,i_2,\dotsc) - \pi^{(u)}(i_1,i_2,\dotsc)| \leq |s-u|. \]
\end{lem}
\begin{proof}
    Changing $s$ to $u$ can change the first coordinate of the point in the attractor but none of the other coordinates. 
    There exist $b_1,b_2,\dotsc \in D_{2^5}$ (determined by $i_1,i_2,\dotsc$) such that 
    \begin{align*}
        |\pi^{(s)}(i_1,i_2,\dotsc) - \pi^{(u)}(i_1,i_2,\dotsc)| &= |s-u|\left(\frac{b_1}{2^5} + \frac{b_2}{(2^{5})^2} + \dotsb \right) \\
        &\leq |s-u|\left(\frac{2^5 - 1}{2^5} + \frac{2^5 - 1}{(2^{5})^2} + \dotsb \right) \\
        &\leq |s-u|. \qedhere
    \end{align*}
\end{proof}

In the proofs in the sections below, we make no attempt to obtain the exact values of the dimensions, only bounds sufficient to deduce that they take different values. 

\subsection{Lower bound for upper box dimension}

Let $n$ be a large integer. Recall that 
\[ t_n \coloneqq \sum_{j=1}^{n} \frac{1}{2^{5 (j!)}}, \] 
which can be written as $p_n/2^{5(n!)}$ for some non-negative integer $p_n \in D_{2^{5(n!)}}$. 
Consider images of $(0,0,0)$ under compositions $\phi^{(t_n)}_{i_1} \circ \dotsb \circ \phi^{(t_n)}_{i_{2(n!)}}$ with $i_1,\dotsc,i_{n!}$ from the $F_{a,b,c}$ maps and $i_{n!+1},\dotsc,i_{2(n!)}$ from the $G_d$ maps. We see that the points 
\[ \left( \frac{A+Bt_n}{2^{5(n!)}} , \frac{D}{2^{10(n!)}}, \frac{C}{2^{10(n!)}}  \right), \qquad A,B,D \in D_{2^{5(n!)}}, C \in D_{2^{10(n!)}}  \] 
are all contained in $F^{(t_n)}$. 
The $x$-coordinate can be expressed as $\frac{A \cdot 2^{5(n!)} + B p_n}{2^{10(n!)}}$. The $2^{10(n!)}$ numerators are distinct because reduction modulo $2^{5(n!)}$ gives $B p_n \mod (2^{5(n!)})$; since $p_n$ is odd this determines $B$, and the numerator then determines $A$. 
All these points are $2^{-10 (n!)}$-separated. 
By Lemma~\ref{l:varys}, the corresponding points in $F^{(t)}$ differ by at most $2^{-5\cdot (n+1)! + 1}$, which is much less than $2^{-10 (n!)}/10$ when $n$ is large. 
Therefore for all sufficiently large $n$, $F^{(t)}$ contains at least $(2^{5 (n!)})^5$ points which are $2^{-10 (n!)}/10$-separated. It follows that 
\[ \ubdim{F^{(t)}} \geq \frac{\log((2^{5 (n!)})^5)}{- \log(2^{-10 (n!)})} = \frac{5}{2}. \] 

\subsection{Upper bound for lower box dimension}
The key estimate is the following lemma, which says that if $s$ is a rational number with a smaller denominator then $F^{(s)}$ can be covered more efficiently. This is due to the increased number of exact overlaps in the $x$-coordinate. 
\begin{lem}\label{l:upperboundcover}
    For all non-negative integers $k$ and all rational numbers $p/q \in [0,1]$ with $q \geq 1$, $F^{(p/q)}$ can be covered by $\lesssim q^{3/2} \cdot 2^{49 k / 2}$ cubes of size $2^{-10 k + 1}$. 
\end{lem}
\begin{proof}
    Consider a string $(i_1,\dotsc,i_k,\hat{i}_{k+1},\dotsc,\hat{i}_{2k})$. 
    The $x$-coordinate of the image of $(0,0,0)$ under $\phi^{(p/q)}_{i_1} \circ \dotsb \circ \phi^{(p/q)}_{i_{k}}$ can be written as a fraction of the form $\frac{Aq + Bp}{q \cdot 2^{5k}}$ with $A,B \in D_{2^{5k}}$, and this lies in $[0,2]$, giving $\lesssim q \cdot 2^{5k}$ possible values. 
    In each of the first $k$ positions there are at most $2^{10} + 2^5$ choices for the translation in the $y$ and $z$ directions, so the strings $(i_1,\dotsc,i_k)$ give rise to 
    \begin{equation}\label{e:numberofkcylinders} 
        \lesssim q \cdot 2^{5k} (2^{10} + 2^5)^k \leq q \cdot 2^{16 k} 
    \end{equation}
    distinct level-$k$ cylinder sets. 

    We now turn to the second half of the string. For any string $(\hat{i}_{k+1},\dotsc,\hat{i}_{2k})$, we can choose representatives $(i_{k+1},\dotsc,i_{2k})$ of the equivalence classes. 
    Now fix a pattern of symbols $F$ and $G$ of length $k$, and let $l$ be the number of $F$-symbols in this pattern. 
    For the subset of strings $(i_{k+1},\dotsc,i_{2k})$ which follow this pattern, the number of possible $x$-coordinates of $\phi^{(p/q)}_{i_{k+1}} \circ \dotsb \circ \phi^{(p/q)}_{i_{2k}}(0,0,0)$ is 
    \[ \lesssim \min\{ 2^{10l}, q\cdot 2^{5k} \} \leq \sqrt{q\cdot 2^{10 l + 5k}} = \sqrt{q} \cdot 2^{5l + 5k/2}, \] 
    while the number of possible $y$-coordinates is at most $2^{5(k-l)}$. 
    Thus there are $\lesssim 2^{5(k-l)} \cdot \sqrt{q} \cdot 2^{5l + 5k/2} = \sqrt{q} \cdot 2^{15 k / 2}$ possible $(x,y)$-coordinates of $\phi^{(p/q)}_{i_{k+1}} \circ \dotsb \circ \phi^{(p/q)}_{i_{2k}}(0,0,0)$ (independent of $l$) for this given pattern. 
    There are $2^k$ possible patterns, giving a total of $\lesssim \sqrt{q} \cdot 2^{17k/2}$ possible $(x,y)$-translations of $\phi^{(p/q)}_{i_{k+1}} \circ \dotsb \circ \phi^{(p/q)}_{i_{2k}}(0,0,0)$. 
    Multiplying by~\eqref{e:numberofkcylinders} gives a total of $\lesssim q^{3/2} \cdot 2^{49 k/2}$ cubes, as required. 
\end{proof} 

Upper bounding the lower box dimension is now straightforward. 
We want to use a sequence of scales $r_n$ which are large enough that $|t - t_n| \ll r_n$, but small enough that the $q$-term (applied with $q = 2^{5(n!)}$, the denominator of $t_n$) does not contribute significantly in the covering number estimate at scale $r_n$ from Lemma~\ref{l:upperboundcover}. 
It turns out that $r_n = 2^{-10 \lfloor(n+1)! / 3\rfloor}$ works. Indeed, 
\begin{equation*}
    |t - t_n | < \frac{2}{2^{5(n+1)!}} < \frac{r_n}{10} 
\end{equation*}
for all sufficiently large $n$, so Lemma~\ref{l:varys} gives $N_{r_n}(F^{(t)}) \approx N_{r_n}(F^{(t_n)})$.
Applying Lemma~\ref{l:upperboundcover} with $q = 2^{5(n!)}$ and $k = \lfloor(n+1)! / 3\rfloor$ gives 
\begin{equation}\label{e:applyupperboundlemma}
    N_{r_n}(F^{(t_n)}) \lesssim (2^{5(n!)})^{3/2} \cdot 2^{(49/2) \lfloor(n+1)! / 3\rfloor}. 
\end{equation}
Thus using $N_{r_n}(F^{(t)}) \approx N_{r_n}(F^{(t_n)})$ followed by~\eqref{e:applyupperboundlemma}, 
\begin{align*}
    \lbdim{F^{(t)}} &\leq \liminf_{n \to \infty} \frac{\log N_{r_n}(F^{(t)})}{-\log r_n} \\
    &= \liminf_{n \to \infty} \frac{\log N_{r_n}(F^{(t_n)})}{-\log r_n} \\
    &\leq \liminf_{n \to \infty}\frac{(49/2) \lfloor(n+1)! / 3\rfloor + O(n!)}{10 \lfloor(n+1)! / 3\rfloor} \\
    &= \frac{49}{20}.
\end{align*}

\subsection{Lower bound for lower box dimension}
Let $P$ denote the projection of $F^{(t)}$ onto the $xy$-plane, noting that $P$ is an (overlapping) self-similar set. 
As in the proof of the lower bound for $\ubdim{F^{(t)}}$, we see that $P$ contains $2^{15 (n!)}$ points of the form 
\[ \left( \frac{A+Bt}{2^{5(n!)}} , \frac{D}{2^{10(n!)}} \right), \qquad A,B,D \in D_{2^{5(n!)}}, \] 
which are $2^{-10 (n!)}/10$-separated for all $n$ sufficiently large. 
Thus $\ubdim{P} \geq 3/2$. 
But $P$ is self-similar, so $\lbdim{P} = \ubdim{P} \geq 3/2$ by~\cite{Falconer1989}. 
For all $\varepsilon > 0$ and  sufficiently large $k \in \N$, we can therefore find a $2^{-5k}$-separated subset $S \subset P$ of cardinality $\gtrsim 2^{((15/2) -\varepsilon) k}$. 
The images of $(x,y,0)$ for $(x,y) \in S$ (which because of the $F_{a,b,0}$ maps lie in $F^{(t)}$) under compositions of $k$ IFS maps of type $F_{a,0,c}$ give points of the form 
\[  \left\{ \left( \frac{A + x}{2^{5k}} , \frac{y}{2^{5k}}, \frac{C}{2^{10k}} \right) : (x,y) \in S  \right\}, \qquad A \in D_{2^{5k}}, C \in D_{2^{10k}}. \] 
We can find a constant proportion of these points which are $2^{-10k}$-separated (by restricting $A$ to multiples of $3$, for instance). This gives a lower bound 
\[ N_{2^{-10k}}(F^{(t)}) \gtrsim 2^{((15/2)-\varepsilon) k} \cdot 2^{15k} = 2^{((45/2)-\varepsilon) k} \]
for all large $k$. Since consecutive scales $2^{-10k}$ and $2^{-10(k+1)}$ differ by a constant factor and $\varepsilon$ was arbitrary, $\lbdim{F^{(t)}} \geq 45/20 = 9/4$.

\subsection{Upper bound for Hausdorff dimension}

The key observation is that the projection of $F^{(t)}$ onto the $yz$-plane is a Bedford--McMullen carpet on a $2^5 \times 2^{10}$ grid. 
The $F_{a,b,c}$ maps result in one column having all $2^{10}$ maps, while the $G_d$ maps give each other column just one map. 
The formula of Bedford~\cite{Bedford} and McMullen~\cite{McMullen} gives the Hausdorff dimension of this carpet as 
\[ \frac{\log ((2^{10})^{1/2} + (2^5 - 1)\cdot (1^{1/2}) )}{\log (2^5)} = \frac{\log(2^6 - 1)}{\log(2^5)} < \frac{6}{5}. \] 
Since $F^{(t)}$ lies in the product of this carpet with an interval, 
\[ \hdim{F^{(t)}} < 1 + \frac{6}{5} = \frac{11}{5}. \]

We have proved Theorem~\ref{t:main} by establishing that 
\begin{equation}\label{e:alldimestimates} 
    \hdim{F^{(t)}} < 2.20 < 2.25 \leq \lbdim{F^{(t)}} \leq 2.45 < 2.50 \leq \ubdim{F^{(t)}}. 
\end{equation}

\subsection{Proof of Corollary \ref{cor:higher}}
We first consider the $d=4$ case. 
Let $\Phi = \{\phi_i\}_{i \in D_{2^{20} + 2^5 - 1}}$ be the IFS in Theorem~\ref{t:main}, and let $F$ be its attractor. 
For $i \in D_{2^{20} + 2^5 - 1}$, define $\widetilde{\phi}_i \colon \R^4 \to \R^4$ by 
\[ \widetilde{\phi}_i(\bx,\zeta) \coloneqq \left(\phi_i(\bx), \frac{\zeta}{2^{2^{20}}} + \frac{i}{2^{20} + 2^5 - 1} \right) \qquad \mbox{ for } (\bx,\zeta) \in \R^3 \times \R \] 
(here, $2^{2^{20}}$ could be taken to be any sufficiently large integer). 
Let $\widetilde{F} \subset \R^4$ be the attractor of $\widetilde{\Phi} \coloneqq \{\widetilde{\phi}_i\}_{i \in D_{2^{20} + 2^5 - 1}}$. 
Then $\widetilde{F}$ satisfies the strong separation condition because the images of $[0,1]$ in the last coordinate are pairwise disjoint and contained in $[0,1]$. 
Now, the (Lipschitz) orthogonal projection of $\widetilde{F}$ onto the first three coordinates is $F$, so 
\[ \lbdim{\widetilde{F}} \geq \lbdim{F} \qquad \mbox{ and } \quad \ubdim{\widetilde{F}} \geq \ubdim{F}.\] 
On the other hand, $\widetilde{F}$ is contained in the product of $F$ with an (Ahlfors-regular) strongly separated self-similar Cantor set in the line of dimension 
\[ \frac{\log(2^{20} + 2^5 - 1)}{\log(2^{2^{20}})} < \frac{21}{2^{20}} < 0.01, \] 
so 
\[ \hdim{\widetilde{F}} < \hdim{F} + 0.01 \quad \mbox{ and } \quad \lbdim{\widetilde{F}} < \lbdim{F} + 0.01. \]
Combined with the dimension estimates on $F$ from~\eqref{e:alldimestimates}, we see that 
\[ \hdim{\widetilde{F}} < \lbdim{\widetilde{F}} < \ubdim{\widetilde{F}}, \] 
as required. 

Finally, when $d > 4$, we can simply take the product of $\widetilde{F}$ with $d-4$ copies of the middle-third Cantor set (each copy of this Ahlfors-regular set adds $\log 2 / \log 3$ to each dimension), completing the proof of Corollary \ref{cor:higher}.

\end{document}